\documentclass{amsart}
\usepackage{amsmath,amscd,amssymb}
\usepackage{amsfonts}
\usepackage[all]{xy}
\usepackage{mathtools}
\usepackage{enumerate}
\usepackage{color}

\numberwithin{equation}{subsection}
\theoremstyle{plain}
\newtheorem{conj}[subsection]{Conjecture}
\newtheorem{thm}[subsection]{Theorem}

\newtheorem{prop}[subsection]{Proposition}
\newtheorem{lemma}[subsection]{Lemma}
\newtheorem{cor}[subsection]{Corollary}

\theoremstyle{definition}
\newtheorem{defn}[subsection]{Definition}
\newtheorem{example}[subsection]{Example}
\newtheorem{examples}[subsection]{Examples}
\newtheorem{notn}[subsection]{Notation}
\newtheorem{cont}[subsection]{Contents}
\newtheorem{ackn}[subsection]{Acknowledgement}
\theoremstyle{remark}
\newtheorem{rem}[subsection]{Remark}

\begin{document}
\title{Motivic Euler characteristics, intersection cohomology, and power structures}
\author{Ambrus P\'al}
\date{November 17, 2026}
\address{Mathematical Institute, E\"otv\"os Lor\'and University
1117 Budapest, P\'azm\'any P\'eter s\'et\'any 1/C, Hungary; \newline \hspace*{4mm} 
Department of Mathematical Sciences, UAEU,  UAE}
\email{ambrus.pal@uaeu.ac.ae}
\begin{abstract} We show that the motivic Euler characteristic can be computed from the duality pairing on intersection cohomology for proper, rationally smooth varieties over fields which contain the algebraic closure of $\mathbb Q$. We deduce that in this case the power structure on the Grothendieck ring of varieties over a field of characteristic zero furnished by symmetric powers is compatible with the power structure of the Grothendieck--Witt ring introduced in \cite{PP2} with respect to the motivic Euler characteristic. We prove the analogous claim for another Euler characteristic defined similarly using Betti cohomology. 
\end{abstract}
\maketitle
\pagestyle{myheadings}
\markboth{Ambrus P\'al}{The motivic Euler characteristic, intersection cohomology, and power structures}

\section{Introduction}

\begin{notn} Let $k$ be an arbitrary field of characteristic zero. Let $K_0(\mathrm{Var}_k)$ denote the Grothendieck ring of varieties over $k$, and for every variety $X$ over $k$ let $[X]$ denote its class in $K_0(\mathrm{Var}_k)$. Let $\widehat W(k)$ denote the Grothendieck--Witt ring of symmetric bilinear forms over $k$, and for every $a\in k^*$ let $\langle a\rangle\in\widehat W(k)$ denote the equivalence class of the unique bilinear form $(\cdot,\cdot):k\times k\to k$ such that $(1,1)=a$. Let
$$\chi_{mot}:K_0(\mathrm{Var}_k)\to\widehat W(k)$$
denote the motivic Euler characteristic (for the definition of the latter see \cite{ABOWZ}, \cite{PP1}). It is a ring homomorphism. 
\end{notn}
Next we are going to define a similar invariant for proper varieties using a variant of de Rham cohomology.
\begin{defn} Let $X$ be a variety of pure dimension $n$ over $k$, let $U=X^{ns}$ be its smooth locus, and let $j:U\hookrightarrow X$ be the
inclusion. Equip $\mathcal O_U$ with its canonical integrable connection $d$.
In the category of regular holonomic algebraic $\mathcal D$-modules, put
$$IC_X^{\mathcal D}=j_{!*}(\mathcal O_U,d).$$
For a singular $X$, the $\mathcal D$-module is defined locally using embeddings
into smooth varieties. Let $\mathrm{DR}$ be the dimension-normalized algebraic
de Rham functor, with $\mathrm{DR}(\mathcal O_U,d)=\Omega_U^*[n]$ on $U$.
We call $IC_X=\mathrm{DR}(IC_X^{\mathcal D})$ the {\it intersection complex} of
$X$, and define its {\it intersection cohomology} over $k$ by
$$IH^i(X/k)=\mathbb H^{i-n}(X,IC_X).$$
If $X$ is not pure-dimensional, let $X_1,\ldots,X_r$ be its irreducible
components. We define $IC_X$ as the direct sum of the intersection complexes
of the $X_\alpha$, viewed as complexes on $X$ via the closed immersions
$X_\alpha\hookrightarrow X$, and put
$$IH^i(X/k)=\bigoplus_{\alpha=1}^r IH^i(X_\alpha/k).$$
Each summand uses the dimension of its own component in the preceding
normalization. This construction is algebraic over any field $k$ as above. When $k$ is a subfield of $\mathbb C$, the Riemann--Hilbert correspondence identifies its analytification with the usual intersection
complex; see \cite{HTT}.
\end{defn}
\begin{rem} If $X$ is smooth, then $IH^*(X/k)\cong H_{dR}^*(X/k)$, where $H_{dR}^*$ denotes de Rham cohomology. In general, intersection cohomology is not functorial for arbitrary morphisms. However when $r:Y\to X$ is a projective resolution of singularities, that is, a projective birational morphism with $Y$ smooth, the decomposition theorem and Deligne's splitting associated with an $r$-ample class $\eta$ give an injection:
$$r_\eta^*:IH^*(X/k)\longrightarrow H_{dR}^*(Y/k)$$
which generally depends on the choice of the class $\eta$ (see \cite{DeligneDerived} and Corollary~2.8.2 of \cite{dCM-Aspects}). When $X$ is also smooth then $r_\eta^*$ is the usual functorial pullback on de Rham cohomology; see \cite[Theorem~3.4.1]{dCM-Aspects}.
Projective resolutions exist over every characteristic-zero field by Theorem~3.36 of \cite{KollarResolution}.
\end{rem}

\begin{defn} Now assume that $X$ is proper of equidimension $n$. One of the main results of the theory is that $IH^*(X/k)$ satisfies a form of Poincar\'e duality. Let $r:Y\to X$ be a projective resolution over $k$, fix an $r$-ample class $\eta$, and let $\mathrm{Tr}_Y:H_{dR}^{2n}(Y/k)\to k$ denote the usual trace map. Then let $\langle\cdot,\cdot\rangle_X$ denote the composition:
$$\xymatrix{ IH^n(X/k)\times IH^n(X/k)\ar^{\ \ \ \ \ \ \ \ r^*_{\eta}(\cdot)\cup r^*_{\eta}(\cdot)}[rr] & & H^{2n}_{dR}(Y/k) \ar^{\ \ \ \ \ \ \mathrm{Tr}_Y}[r] & k,}$$
which we will call {\it the duality pairing of $X$}. By Lemma \ref{natural} below this pairing is non-degenerate and independent of the choice of $r$ and $\eta$, and by Lemma \ref{odd-even} below it is alternating when $X$ has odd dimension, and symmetric when $X$ has even dimension. 
\end{defn}
\begin{defn} For every quadratic form $q$ over $k$ let $[q]$ denote its class in $\widehat{\mathrm{W}}(k)$. Let $\mathbb H$ denote the class of the hyperbolic plane in $\widehat{\mathrm{W}}(k)$. By slight abuse of notation for every $X$ as above with even dimension $n$ let $[IH^n(X/k)]$ denote the class of  $IH^n(X/k)$ equipped with the quadratic form $\langle\cdot,\cdot\rangle_X$. Then we define the {\it intersection cohomology Euler characteristic} $\chi_{IH}(X)\in\widehat{\mathrm{W}}(k)$ of $X$ as
$$\chi_{IH}(X)=\big(\sum_{i<n}(-1)^i\dim(IH^i(X/k))\big)\cdot\mathbb H+
\begin{cases}\frac{-1}{2}\dim(IH^n(X/k))\cdot\mathbb H,&\textrm{if $n$ is odd,}\\
[IH^n(X/k)],&\textrm{if $n$ is even.}\end{cases}$$
By the above $\chi_{IH}(X)$ is well-defined, when $n$ is even. Since the duality pairing on $IH^n(X/k)$ is alternating, when $n$ is odd then $\dim(IH^n(X/k))$ is even, so $\chi_{IH}(X)$ is well-defined in this case, too. We extend the definition of the intersection cohomology Euler characteristic to proper varieties over $k$ whose connected components are equidimensional as the sum of the intersection cohomology Euler characteristic of their connected components. 
\end{defn}
By the above this definition specialises to the motivic Euler characteristic when $X$ is smooth. Therefore it is natural to ask under which more general conditions they are equal.
\begin{defn}\label{geometric-rational-smoothness}
Let $X$ be a pure $n$-dimensional variety over $k$.  Write
$\underline{k}^{\mathrm{dR}}_X[n]$ for the algebraic de Rham realization of
the shifted constant object on $X$: it is obtained by inverse image of the
unit object along $X\to\operatorname{Spec}k$ in the derived category of
regular holonomic algebraic $\mathcal D$-modules, normalized so that on a
smooth $X$ it is $\Omega_X^*[n]$.  We say that $X$ is \emph{rationally
smooth over $k$} if the canonical morphism
$$\underline{k}^{\mathrm{dR}}_X[n]\longrightarrow IC_X$$
which restricts to the identity over $X^{ns}$ is a quasi-isomorphism.  Every
smooth $X$ is rationally smooth.
\end{defn}
\begin{rem}\label{rem:rational-smoothness-base-change}
This condition is preserved and detected by every extension $K/k$ of
characteristic-zero fields.  Indeed, scalar extension commutes with the
constant object, the intermediate extension defining $IC_X$, and the
canonical morphism above; faithful flatness detects whether its cone
vanishes.  Consequently, if $X$ is defined over a finitely generated
subfield $k_0\subset k$, the condition is independent of the model over
$k_0$ and can be checked after any embedding $k_0\hookrightarrow\mathbb C$.
Over $\mathbb C$, the Riemann--Hilbert correspondence identifies the
canonical morphism with
$$\mathbb C_{X(\mathbb C)}[n]\longrightarrow IC_{X(\mathbb C)}.$$
Thus $X$ is rationally smooth in the sense of the preceding definition
exactly when $X(\mathbb C)$ is a rational homology manifold in the classical
sense of \cite[Definition~8.2.20]{HTT}; see also
\cite[Propositions~8.2.15 and 8.2.21]{HTT}.  For the reverse implication
of the stated equivalence, use Verdier self-duality of $IC_{X(\mathbb C)}$.
The criterion with $\mathbb C$-coefficients is equivalent to the usual one
with $\mathbb Q$-coefficients by extension of scalars.
\end{rem}
\begin{rem} If $X$ is rationally smooth, it is locally irreducible, and hence it is the disjoint union of its irreducible components. In particular these irreducible components are also rationally smooth, and if $X$ is proper, its intersection cohomology Euler characteristic is defined. 
\end{rem}
We address the question above in our first main result:
\begin{thm}\label{main-a} Assume that $k$ contains the algebraic closure of
$\mathbb Q$. Let $X$ be a proper rationally smooth variety over $k$. Then
$$\chi_{IH}(X)=\chi_{mot}(X).$$
\end{thm}
Our primary motivation is to apply these results to symmetric powers of smooth varieties to deduce new cases of the main conjecture of \cite{PP1}, which we will formulate next. 
\begin{defn} In this paper every ring is commutative with unity unless otherwise stated. A power structure on a ring $R$ is an homomorphism
$$a_*:R\to 1+tR[[t]],\quad x\mapsto 1+a_1(x)t+a_2(x)t^2+\cdots$$
from the additive group of $R$ to the subgroup $1+tR[[t]]$ of the multiplicative group $R[[t]]^*$ such that $a_1(x)=x$ for every $x\in R$.  
\end{defn}
\begin{examples} $(i)$ For a quasi-projective variety $X$ over
$k$, let $X^{(n)}$ be its $n$-th symmetric power and put
$s_*([X])=\sum_{n\ge0}[X^{(n)}]t^n$. For an arbitrary variety $X$,
choose a finite stratification into quasi-projective locally closed
subvarieties $X_i$ and set $s_*([X])=\prod_i s_*([X_i])$. For a closed
subvariety of a quasi-projective variety, stratifying each symmetric
power by the number of points, counted with multiplicity, on that
subvariety gives the product of the series for the subvariety and its
complement. Applying this identity to a common refinement shows that
the definition is independent of the stratification and respects the
scissor relations. The resulting map
$$s_*:K_0(\mathrm{Var}_k)\to 1+tK_0(\mathrm{Var}_k)[[t]],\quad x\mapsto 1+s_1(x)t+s_2(x)t^2+\cdots$$
is a power structure on $K_0(\mathrm{Var}_k)$ (see \cite{GZLMH}), which we will call the {\it motivic power structure} on $K_0(\mathrm{Var}_k)$.

$(ii)$ There is a unique power structure 
$$a_*:\widehat{\mathrm{W}}(k)\to 1+t\widehat{\mathrm{W}}(k)[[t]],\quad x\mapsto 1+a_1(x)t+a_2(x)t^2+\cdots$$
on $\widehat{\mathrm{W}}(k)$ characterised by the property:
$$a_n(\langle a\rangle)=\langle a^n\rangle,\quad(\forall a\in k^*).$$
(See \cite{McGarraghy}.) We will call this the {\it algebraic power structure} on
$\widehat{\mathrm{W}}(k)$.

$(iii)$ There is a unique power structure 
$$b_*:\widehat{\mathrm{W}}(k)\to 1+t\widehat{\mathrm{W}}(k)[[t]],\quad x\mapsto 1+b_1(x)t+b_2(x)t^2+\cdots$$
on $\widehat{\mathrm{W}}(k)$ characterised by the property:
$$b_n(\langle a\rangle)=\langle a^n\rangle+
\lfloor\frac{n}{2}\rfloor(\langle 2\rangle+\langle a\rangle-\langle 1\rangle-\langle 2a\rangle),\quad(\forall a\in k^*).$$
(See \cite{PP2}.) We will call this the {\it arithmetic power structure} on
$\widehat{\mathrm{W}}(k)$.
\end{examples}
\begin{rem}\label{alg=ar} As usual let $H^*(k,\mathbb Z/2\mathbb Z)$ denote the Galois cohomology of $k$ with coefficients in $\mathbb Z/2\mathbb Z$. The arithmetic power structure is the same as the algebraic power structure if and only if the cup product:
$$\cdot\cup[2]:H^1(k,\mathbb Z/2\mathbb Z)\to H^2(k,\mathbb Z/2\mathbb Z),\quad x\mapsto x\cup[2]\quad(\forall x\in H^1(k,\mathbb Z/2\mathbb Z))$$
with the Kummer class $[2]$ of $2$ is zero (see Corollary \ref{powers-agree}  below). This is not the case when $k$ is a number field such that $\sqrt{2}\not\in k$ (see Corollary 3.34 of \cite{PP2} on page 116). However the power structures are equal when $k$ contains the algebraic closure of $\mathbb Q$, because $2$ is a square in $k$ in this case.
\end{rem}
\begin{defn} For every ring homomorphism $\chi:R\to S$ let the same symbol denote the ring homomorphism $R[[t]]\to S[[t]]$ given by
$$\sum_{n=0}^{\infty}a_nt^n\mapsto\sum_{n=0}^{\infty}\chi(a_n)t^n$$
by slight abuse of notation. Let
$$a_*:R\to 1+tR[[t]]\quad\textrm{and}\quad b_*:S\to 1+tS[[t]]$$
be power structures on the rings $R$ and $S$, respectively, and let $\chi:R\to S$ be as above. We say that $a_*$ is compatible with $b_*$ with respect to $\chi$ if the diagram:
$$\xymatrix{ R \ar[r]^{\chi} \ar[d]_{a_*} & S \ar[d]_{b_*} \\
 1+tR[[t]] \ar[r]^{\chi}  & 1+tS[[t]] }$$
is commutative. 
\end{defn}
\begin{conj}\label{power} The motivic power structure $s_*$ is compatible with the arithmetic power structure $b_*$ with respect to $\chi_{mot}$. 
\end{conj}
The second main result of this paper is the following
\begin{thm}\label{main-b} Assume that $k$ contains the algebraic closure of
$\mathbb Q$. Then Conjecture \ref{power} holds for $k$. 
\end{thm}
It is possible to prove an analogue of the theorem above for a topological variant of the motivic Euler characteristic, which we will introduce next. 
\begin{defn} For every variety $X$ over $\mathbb C$ let $H^*_B(X,\mathbb Q)=H^*(X(\mathbb C),\mathbb Q)$ denote its Betti cohomology with rational coefficients. Now assume that $X$ is smooth and proper of equidimension $n$, and let
$$(\cdot,\cdot)_X : H^n_B(X,\mathbb Q)\times H^n_B(X,\mathbb Q)\longrightarrow \mathbb Q$$
be the middle-dimensional Poincar\'e duality pairing, given by cup product followed by the trace map $\operatorname{Tr}_X:H^{2n}_B(X,\mathbb Q)\to\mathbb Q$. This pairing is alternating, when $n$ is odd, and it is symmetric, when $n$ is even. By slight abuse of notation for every $X$ as above with even dimension $n$ let $[H^n_B(X,\mathbb Q)]$ denote the class of $H^n_B(X,\mathbb Q)$ equipped with the quadratic form
$(\cdot,\cdot)_X$. Then we define the {\it Betti cohomology Euler characteristic}
$\chi_B(X)\in\widehat{\mathrm{W}}(\mathbb Q)$ of $X$ as
$$\chi_B(X)=\big(\sum_{i<n}(-1)^i\dim(H^i_B(X,\mathbb Q))\big)\cdot\mathbb H+
\begin{cases}\frac{-1}{2}\dim(H^n_B(X,\mathbb Q))\cdot\mathbb H,&\textrm{if $n$ is odd,}\\
[H^n_B(X,\mathbb Q)],&\textrm{if $n$ is even.}\end{cases}$$
By the above $\chi_B(X)$ is well-defined, when $n$ is even. Since the duality pairing on $H^n_B(X,\mathbb Q)$ is alternating, when $n$ is odd then $\dim(H^n_B(X,\mathbb Q))$ is even, so $\chi_B(X)$ is well-defined in this case, too. We extend the definition of the Betti cohomology Euler characteristic to smooth and proper varieties over $\mathbb C$ which are not necessarily equidimensional as the sum of the Betti cohomology Euler characteristic of their connected components. 
\end{defn}
\begin{thm}\label{prop:BittnerMap} There is a unique ring homomorphism
$$\chi_B : K_0(\mathrm{Var}_{\mathbb C})\longrightarrow
\widehat{W}(\mathbb Q)$$
such that $\chi_B(X)$ is the Betti cohomology Euler characteristic as defined above for every smooth and proper variety of equidimension $n$ over $\mathbb C$. 
\end{thm}
The third main result of this paper is the following
\begin{thm}\label{main-c} The motivic power structure $s_*$ is compatible with the arithmetic power structure $b_*$ with respect to $\chi_B$. 
\end{thm}
Both Theorems \ref{main-b} and \ref{main-c} could be formulated with the algebraic power structure instead of the arithmetic power structure and remain true. This is clear for Theorem \ref{main-b}, because the two power structures are equal on the target ring by Remark \ref{alg=ar}. For Theorem \ref{main-c}, the two power structures are not equal on the target ring, but they are equal restricted to a subring $SW(\mathbb Q)\subset\widehat W(\mathbb Q)$ which contains the image of $\chi_B$ (see the proof of Theorem \ref{prop:BittnerMap} and Corollary \ref{power-agree-special} below). Therefore we will only need to show the corresponding claims for the algebraic power structure only. 

The proof of Theorem \ref{main-a} begins by using standard arguments to reduce to the case when $k$ is a finitely generated extension of $\mathbb C$. In this case we apply the real self-duality identity to the total spaces of families of rational homology manifolds from \cite{FPSaito}, which is a refinement of the original Brasselet--Sch\"urmann--Yokura conjecture (see \cite{BSY}). To pass from this relative identity to the claimed equality on the generic fibre, we compare its self-dual class with the motivic Euler characteristic by a generic algebraic de Rham realization and relative de Rham--Betti comparison. 

Theorem \ref{main-b} follows from Theorem \ref{main-a} and Bittner's theorem, since symmetric powers of smooth projective varieties have finite quotient singularities, and therefore are rationally smooth. Theorem \ref{main-c} follows the same way from \cite{FPSaito}, although the somewhat weaker results of \cite{BobadillaPallares} are sufficient here, the corresponding computation of the real pairing on symmetric powers, and the fact that equality of ranks and the injectivity of $\widehat W(\mathbb Q)\to\widehat W(\mathbb R)$ on $SW(\mathbb Q)$ lift the result to $\widehat W(\mathbb Q)$ (see Lemma \ref{sylvester} below). Note that Remark~\ref{rem:betti-hodge-powers} gives a shorter proof of Theorem~\ref{main-c} using the classical formula for the Hodge--Deligne
polynomials of symmetric powers, but we prefer to give also the proof mentioned above using the duality pairing, parallel to the argument for algebraic de Rham cohomology, in
order to emphasise the analogy with the algebraic de Rham case.
\begin{rem} The reader might wonder if Theorem \ref{main-a} holds without the assumption that $k$ contains the algebraic closure of $\mathbb Q$, but this is not the case. In fact the symmetric square of very simple rational surfaces already give counterexamples, see Example \ref{blowup}.
\end{rem}
\begin{cont}
In Section~\ref{sec:Betti} we study the Betti cohomology
Euler characteristic and prove Theorems~\ref{prop:BittnerMap}
and~\ref{main-c}. In Section~\ref{sec:IH-symmetric-powers} we verify
that the intersection cohomology Euler characteristic is well-defined,
compute it on symmetric powers of smooth projective varieties, and
deduce Theorem~\ref{main-b} from Theorem~\ref{main-a}. In
Section~\ref{sec:dR-comparison} we prove Theorem~\ref{main-a} using
the real self-duality refinement of the Brasselet--Sch\"urmann--Yokura
conjecture.
\end{cont}
\begin{ackn} The author wishes to thank Endre Szab\'o for some discussions related to the contents of this article. The author also acknowledges that certain parts of the initial sketches of the paper were developed via conversations with ChatGPT, but the author thoroughly reviewed and revised the manuscript, and he takes full responsibility for the final version of the paper. 
\end{ackn}

\section{The case of Betti cohomology}\label{sec:Betti}

\begin{defn} We say that a quadratic form $q$ over a field $F$ is special if it is isomorphic to a diagonal form:
$$\langle1\rangle\oplus\cdots\langle1\rangle\oplus
\langle-1\rangle\oplus\cdots\oplus\langle-1\rangle,$$
that is, with only $1$ and $-1$ as diagonal entries. Let $SW(\mathbb Q)\subset\widehat{W}(\mathbb Q)$ be the subgroup generated by the special forms. This is clearly the same as the subgroup generated by $\langle 1\rangle$ and $\langle -1\rangle$. Because $\{\langle 1\rangle,\langle -1\rangle\}$ is a subgroup of $\widehat{W}(\mathbb Q)^*$ we get that $SW(\mathbb Q)$ is actually a subring of $\widehat{W}(\mathbb Q)$. If $[q]\in SW(\mathbb Q)$, choose special quadratic forms
$q_+$ and $q_-$ with $[q]=[q_+]-[q_-]$. Witt cancellation gives
$q\oplus q_-\simeq q_+$, and \cite[Proposition~2.17]{Pa} then shows
that $q$ is special.
\end{defn}
\begin{lemma}\label{sylvester} The forgetful map $\iota:\widehat W(\mathbb Q)\to\widehat W(\mathbb R)$ induced by extension of scalars restricted to $SW(\mathbb Q)$ is injective. 
\end{lemma}
\begin{proof} Since $SW(\mathbb Q)$ is generated as an abelian group by
$\langle 1\rangle$ and $\langle-1\rangle$, every $x\in SW(\mathbb Q)$ can be written as $x=a\langle1\rangle+b\langle-1\rangle$ for some $a,b\in\mathbb Z$. By Sylvester's law of inertia every element of $\widehat W(\mathbb R)$ can be written uniquely in the form $p\langle1\rangle\oplus q\langle-1\rangle$ for some $p,q\in\mathbb Z$. Therefore if $\iota(x)=0$, then $a=b=0$, and hence $x=0$. 
This proves that the restriction of $\iota$ to $SW(\mathbb Q)$ is injective.
\end{proof}
\begin{thm}\label{special-middle} Let $X$ be a smooth and proper variety of equidimension $n$ over $\mathbb C$, where $n$ is even. Then $[H^n_B(X,\mathbb Q)]$ is special. 
\end{thm}
\begin{proof}
Integral Poincar\'e duality gives a unimodular pairing on
$H^n_B(X,\mathbb Z)$ modulo torsion. Apply \cite[Theorem~3.17]{Pa}
to its rational extension, as in \cite[equation~(3.17.1) in the proof
of Theorem~1.5]{Pa}.
\end{proof}
\begin{cor}\label{image-special} For every smooth and proper variety $X$ over
$\mathbb C$ we have $\chi_B(X)\in SW(\mathbb Q)$. 
\end{cor}
\begin{proof} For a smooth proper variety of odd dimension, $\chi_B(X)$ is a multiple of the hyperbolic plane $\mathbb H=\langle1\rangle+\langle-1\rangle$, hence lies in $SW(\mathbb Q)$.  For a smooth proper variety of even dimension
$\chi_B(X)$ is the sum of a special middle form by Theorem \ref{special-middle} and a multiple of $\mathbb H$, hence lies in $SW(\mathbb Q)$, too.  
\end{proof}
\begin{notn} Let $\operatorname{rank}:\widehat W(\mathbb R)\to\mathbb Z$ be the rank homomorphism, and let $\operatorname{sgn}:\widehat W(\mathbb R)\to\mathbb Z$ be the signature homomorphism. For every variety $X$ over
$\mathbb C$ let $b_i(X)=\dim H^i_B(X,\mathbb Q)$, and let 
$\chi_{\mathrm{top}}(X)=\sum_{i\ge0}(-1)^ib_i(X)$ denote the usual topological Euler characteristic. 
\end{notn}
\begin{lemma}\label{rank} Let $X$ be a smooth and proper variety of equidimension $n$ over $\mathbb C$. Then $\operatorname{rank}\bigl(\chi_B(X)\bigr)=\chi_{\mathrm{top}}(X)$. 
\end{lemma}
\begin{proof} Since $\operatorname{rank}(\mathbb H)=2$,we have:
$$\operatorname{rank}\bigl(\chi_B(X)\bigr)=
2\sum_{i<n}(-1)^i b_i(X)+(-1)^n b_n(X).$$
By Poincar\'e duality we have $b_{2n-i}(X)=b_i(X)$ for every $i$. Moreover, since $2n$ is even, we have $(-1)^{2n-i}=(-1)^i$, so 
\begin{align*}
 \sum_{i=0}^{2n}(-1)^i b_i(X)
 &=\sum_{i<n}(-1)^i b_i(X)+(-1)^n b_n(X)
   +\sum_{i>n}(-1)^i b_i(X)\\
 &=2\sum_{i<n}(-1)^i b_i(X)+(-1)^n b_n(X),
\end{align*}
which is the asserted equality.
\end{proof}
\begin{defn} For a smooth proper complex variety $T$ of pure dimension, set
$$
 \sigma(T)=
 \begin{cases}
 \operatorname{sgn}\bigl(H^{\dim_{\mathbb C}T}_B(T,\mathbb R),
 (\cdot,\cdot)_T\bigr),
 &\text{if $\dim_{\mathbb C}T$ is even,}\\
 0,&\text{if $\dim_{\mathbb C}T$ is odd.}
 \end{cases}
$$
For a smooth proper variety of mixed dimension, sum over
its connected components. Thus the definition of $\chi_B$ and
Lemma~\ref{rank} give
\begin{equation}\label{eq:rank-signature-Betti}
 \operatorname{rank}\bigl(\chi_B(T)\bigr)=\chi_{\mathrm{top}}(T),
 \qquad
 \operatorname{sgn}\bigl(\iota(\chi_B(T))\bigr)=\sigma(T),
\end{equation}
where
$\iota:\widehat W(\mathbb Q)\to\widehat W(\mathbb R)$ is extension of
scalars.
\end{defn}
\begin{proof}[Proof of Theorem~\ref{prop:BittnerMap}]
By \cite[Theorem~3.1]{Bittner}, the classes of smooth proper varieties
generate $K_0(\mathrm{Var}_{\mathbb C})$ as an abelian group. Hence
$\chi_B$ is unique, and Corollary~\ref{image-special} shows that its
image lies in $SW(\mathbb Q)$. To obtain the additive map we must
verify the blow-up relation
\[
 \chi_B(\widetilde X)-\chi_B(E)=\chi_B(X)-\chi_B(Y),
\]
where $\widetilde X$ is the blow-up of a smooth proper $X$ along a
smooth closed subvariety $Y$, and $E$ is the exceptional divisor.
An empty centre gives a trivial relation. Disjoint unions and
successive blow-ups along the connected components of the centre
reduce us to connected $X$ and $Y$. If $Y=X$, both sides are zero.
Write $n=\dim_{\mathbb C}X$ and $c=\operatorname{codim}_X Y>0$.

By Lemma~\ref{sylvester} and Sylvester's law of inertia, it suffices
to compare ranks and real signatures. The ranks agree by
Lemma~\ref{rank} and additivity of the compactly supported Euler
characteristic, since $\widetilde X\setminus E\simeq X\setminus Y$.

To compare signatures, first suppose $n$ is even. Let
$\pi:\widetilde X\to X$, $j:E\hookrightarrow\widetilde X$, and
$\rho:E=\mathbb P(N_{Y/X})\to Y$. Write $j_*$ and $\rho_*$ for
the Gysin maps in real Betti cohomology, and put
$\xi=c_1(\mathcal O_E(1))$. The cohomological blow-up formula
\cite[Theorem~7.31]{Voisin} gives
\[
 H^n_B(\widetilde X,\mathbb R)=\pi^*H^n_B(X,\mathbb R)
 \oplus\bigoplus_{i=1}^{c-1} V_i,
 \qquad
 V_i=j_*\bigl(\xi^{i-1}\cup\rho^*H^{n-2i}_B(Y,\mathbb R)\bigr),
\]
with each $V_i$ identified with the indicated cohomology of $Y$.
Since $\pi$ has degree one, the pairing on the first summand is
that of $X$. It is orthogonal to the $V_i$ by the projection formula
and $\rho_*(\xi^{i-1})=0$ for $i\le c-1$. We also write
$\operatorname{Tr}_T$ for the real scalar extension of the Betti
trace of a smooth proper variety $T$. For $a\in H^{n-2i}_B(Y,\mathbb R)$
and $b\in H^{n-2h}_B(Y,\mathbb R)$, the self-intersection formula
$j^*j_*=-\xi\cup(-)$ and the projection formula give
\[
 \bigl(j_*(\xi^{i-1}\cup\rho^*a),
       j_*(\xi^{h-1}\cup\rho^*b)\bigr)_{\widetilde X}
 =-\operatorname{Tr}_Y\bigl(\rho_*(\xi^{i+h-1})\cup a\cup b\bigr).
\]
This is zero for $i+h<c$, since $\rho_*(\xi^{i+h-1})=0$, and equals
$-\operatorname{Tr}_Y(a\cup b)$ when $i+h=c$, since
$\rho_*(\xi^{c-1})=1$.

Thus $I=\bigoplus_{i<c/2}V_i$ is isotropic. Poincar\'e duality on
$Y$ gives $\dim V_i=\dim V_{c-i}$. Inside the exceptional summand
this shows that $I^\perp/I$ is zero for odd $c$. For even $c$ it is
identified with $V_{c/2}$, since this summand pairs to zero with
$I$ and accounts for the whole quotient by dimension. Its pairing
is the negative of the middle pairing of $Y$. The contribution
outside $I^\perp/I$ consists of hyperbolic planes, obtained by
pairing $I$ with its dual. Consequently
\[
 \sigma(\widetilde X)-\sigma(X)=
 \begin{cases}
 -\sigma(Y),& c\text{ even},\\
 0,& c\text{ odd}.
 \end{cases}
\]
When $n$ is odd the same formula holds: both signatures on the left
are zero, and $Y$ has odd dimension if $c$ is even.

The hyperplane class on each fibre of $E\to Y$ is the restriction
of $\xi$, so the monodromy acts trivially on the cohomology of the
fibre. The Chern--Hirzebruch--Serre theorem \cite{CHS} gives
\[
 \sigma(E)=\sigma(Y)\sigma(\mathbb P^{c-1}).
\]
Thus $\sigma(E)$ is zero for even $c$ and is $\sigma(Y)$ for odd $c$.
Subtracting gives
\[
 \sigma(\widetilde X)-\sigma(E)=\sigma(X)-\sigma(Y).
\]
This proves the required relation in $SW(\mathbb Q)$.

For smooth proper $X$ and $Y$, the K\"unneth formula and the
Chern--Hirzebruch--Serre theorem for the product bundle give
\[
 \chi_{\mathrm{top}}(X\times Y)=\chi_{\mathrm{top}}(X)\chi_{\mathrm{top}}(Y),
 \qquad \sigma(X\times Y)=\sigma(X)\sigma(Y),
\]
with the disconnected case following by additivity. Rank and signature
are multiplicative under tensor products of quadratic forms. By
\eqref{eq:rank-signature-Betti} and Lemma~\ref{sylvester}, we get
$\chi_B(X\times Y)=\chi_B(X)\chi_B(Y)$. The class of a point maps to
$\langle1\rangle$. Since the smooth proper classes generate, the
additive map is a ring homomorphism.
\end{proof}

\begin{defn}\label{witt-ring}
For a field $F$ of characteristic different from two, the Witt ring
$W(F)$ is the quotient of the Grothendieck--Witt ring $\widehat W(F)$
by the ideal generated by the hyperbolic plane $\mathbb H$. This
ideal is $\mathbb Z\mathbb H$, since tensoring a quadratic form with
$\mathbb H$ gives one hyperbolic plane for each dimension of the
quadratic form. Write $\pi_F:\widehat W(F)\to W(F)$ for the quotient
map.
\end{defn}

\begin{lemma}\label{rank-witt-injective}
The homomorphism
\[
 \widehat W(F)\longrightarrow\mathbb Z\times W(F),\qquad
 q\longmapsto\bigl(\operatorname{rank}(q),\pi_F(q)\bigr)
\]
is injective.
\end{lemma}
\begin{proof}
If $\pi_F(q)=0$, then $q=m\mathbb H$ for some $m\in\mathbb Z$.
Its rank is $2m$, so rank zero implies $q=0$.
\end{proof}

\begin{defn}\label{PD-euler}
Let $Y$ be a proper complex variety of pure dimension $d$ such that
$Y(\mathbb C)$ is a rational homology manifold. For $A=\mathbb Q$ or
$\mathbb R$, write $H^i_B(Y,A)=H^i(Y(\mathbb C),A)$. The complex
orientation on the smooth locus determines the fundamental class
$[Y]_{\mathrm{top}}\in H_{2d}(Y(\mathbb C),\mathbb Q)$, given by the
sum of the fundamental classes of its connected components. We use the
same notation for its image in homology with coefficients in $A$. The
middle Poincar\'e duality pairing is
\[
 B_{Y,A}:H^d_B(Y,A)\times H^d_B(Y,A)\longrightarrow A,
 \qquad B_{Y,A}(u,v)=\langle u\cup v,[Y]_{\mathrm{top}}\rangle.
\]
It is perfect by Poincar\'e duality for homology manifolds. Graded
commutativity makes it symmetric for even $d$ and alternating for odd
$d$. In particular, $b_d(Y)$ is even in the latter case. With $\mathbb H$
the hyperbolic plane over $A$, define the \emph{Poincar\'e duality Euler
characteristic} with coefficients in $A$ by
\[
 \chi_{\mathrm{PD},A}(Y)=
 \left(\sum_{i<d}(-1)^i b_i(Y)\right)\mathbb H
 +\begin{cases}
 [H^d_B(Y,A),B_{Y,A}], & d\text{ even},\\[2pt]
 -\dfrac{b_d(Y)}2\mathbb H, & d\text{ odd}
 \end{cases}
 \qquad\text{in }\widehat W(A).
\]
For a variety with components of different dimensions, take the sum
of their classes, each computed in its own dimension. We abbreviate
$\chi_{\mathrm{PD},\mathbb Q}$ to $\chi_{\mathrm{PD}}$. Under the natural
isomorphism
\[
 H^i_B(Y,\mathbb Q)\otimes_{\mathbb Q}\mathbb R
 \xrightarrow{\sim} H^i_B(Y,\mathbb R),
\]
the cup product is obtained by scalar extension. Evaluation on the
fundamental class commutes with the coefficient map on homology, so
$B_{Y,\mathbb R}(u\otimes r,v\otimes s)=rs\,B_{Y,\mathbb Q}(u,v)$.
The Betti numbers are the same with either coefficient field, and
$\iota$ sends the rational hyperbolic plane to the real hyperbolic
plane. Thus $\iota(\chi_{\mathrm{PD}}(Y))=\chi_{\mathrm{PD},\mathbb R}(Y)$.
For smooth proper $Y$, we have $\chi_{\mathrm{PD}}(Y)=\chi_B(Y)$.
\end{defn}

\begin{samepage}
\begin{lemma}\label{lem:BP-lift-special}
Let $Y$ be a proper complex variety such that $Y(\mathbb C)$ is a
rational homology manifold. Then
\[
 \iota\bigl(\chi_B([Y])\bigr)=\chi_{\mathrm{PD},\mathbb R}(Y)
 \qquad\text{in }\widehat W(\mathbb R).
\]
In particular, $\chi_B([Y])$ is the unique class in $SW(\mathbb Q)$
whose real scalar extension is $\chi_{\mathrm{PD},\mathbb R}(Y)$.
\end{lemma}
\end{samepage}

The proof uses the cobordism group of real self-dual constructible
complexes. We give its description in terms of perverse sheaves over
an arbitrary complex variety, which we will also use over a base in
Section~\ref{sec:dR-comparison}.

\begin{defn}\label{real-cobordism}
Let $T$ be a complex variety, let $D_T$ denote real Verdier duality,
and let $\omega_T=D_T\mathbb R_T$ be the real dualizing complex on
$T(\mathbb C)$. We work with bounded complexes of real sheaves with
algebraically constructible cohomology. A perfect pairing on a
complex $K$ is a map $S:K\otimes^{\mathbf L}K\to\omega_T$ whose
adjoint $K\to D_TK$ is an isomorphism. For $\epsilon=1$ or $-1$,
it is $\epsilon$-symmetric if interchanging the factors, with the
Koszul sign, multiplies $S$ by $\epsilon$.

Let $\Omega^\epsilon_{\mathbb R}(T)$ be the abelian group generated
by isometry classes of real perverse sheaves $P$ equipped with
perfect $\epsilon$-symmetric pairings. Orthogonal direct sum gives
addition. For any isotropic perverse subsheaf $L\subset P$, impose
the relation
\[
 [(P,S)]=[(L^\perp/L,\overline S)].
\]
Here $L^\perp$ is the kernel of $P\xrightarrow{\sim}D_TP\to D_TL$,
isotropy means $L\subset L^\perp$, and $\overline S$ is the induced
perfect pairing. Put
$\Omega_{\mathbb R}(T)=\Omega^+_{\mathbb R}(T)\oplus
\Omega^-_{\mathbb R}(T)$. The class of a self-dual complex $(K,S)$
is represented by its perverse cohomology ${}^pH^0(K)$ with the
pairing induced by $S$. This is the perverse-sheaf presentation of
the cobordism group of self-dual constructible complexes
\cite[Proposition~1.1a and Theorems~1.1--1.2]{FPSaito}.
\end{defn}

\begin{proof}[Proof of Lemma~\ref{lem:BP-lift-special}]
At a point, perverse sheaves are vector spaces in degree zero and
Verdier duality is ordinary linear duality. For a symmetric pairing,
passing from $P$ to $L^\perp/L$ removes $\dim L$ hyperbolic planes.
Conversely a hyperbolic plane is zero by the relation for an
isotropic line. Every perfect alternating pairing has a Lagrangian
and hence has zero class. This identifies
$\Omega_{\mathbb R}(\operatorname{Spec}\mathbb C)$ with
$W(\mathbb R)$, and the class of a self-dual complex at the point
is read from its pairing on $H^0$.

For any complex variety $T$, write
\[
 sd_T:K_0(\operatorname{Var}/T)\longrightarrow\Omega_{\mathbb R}(T)
\]
for the real Brasselet--Sch\"urmann--Yokura map. It is additive for
the scissor relations over $T$ and commutes with proper pushforward
\cite[Theorem~4.2]{BSY}, \cite[Corollary~1]{FPSaito}.
For a proper map $g:Z\to T$ from a smooth variety of pure dimension
$e$, its defining formula is
\begin{equation}\label{eq:sd-smooth-source}
 sd_T([g:Z\to T])=g_*[(\mathbb R_Z[e],S_Z)],
\end{equation}
where $S_Z$ comes from multiplication on the constant sheaf and the
complex orientation. On self-dual complexes the proper pushforward
uses $Rg_*$, and the pairing uses the trace
$Rg_*\omega_Z\to\omega_T$ \cite[Remark~1.1c]{FPSaito}.

Now work componentwise on $Y$, with $d=\dim_{\mathbb C}Y$ and
$p:Y\to\operatorname{Spec}\mathbb C$. The real refinement of the
Brasselet--Sch\"urmann--Yokura conjecture gives
\[
 sd_Y([\operatorname{id}_Y])=[(IC_{Y,\mathbb R},S_Y)]
 \qquad\text{in }\Omega_{\mathbb R}(Y),
\]
where $IC_{Y,\mathbb R}$ is the perverse intersection complex and
$S_Y$ extends the orientation pairing on the smooth locus. See
\cite[Theorem~1]{FPSaito} for the rational homology manifold case
and \cite[Theorem~1.2]{BobadillaPallares} for the projective case.

Under $p_*$ the left-hand side becomes $sd_{\operatorname{Spec}\mathbb C}([Y])$.
This map to $W(\mathbb R)$ agrees with
$\pi_{\mathbb R}\circ\iota\circ\chi_B$ on a smooth proper variety
$Z$. By \eqref{eq:sd-smooth-source} its value is the Witt class of the
middle cup-product and trace pairing of $Z$ with real coefficients,
which is zero in odd complex dimension. This is precisely the Witt
image of the class defining $\chi_B(Z)$. Both maps are additive,
and smooth proper classes generate $K_0(\mathrm{Var}_{\mathbb C})$
by \cite[Theorem~3.1]{Bittner}. Thus the image of the left-hand side
is $\pi_{\mathbb R}(\iota(\chi_B([Y])))$.

The right-hand side gives the pairing on the middle intersection
cohomology, the degree-zero hypercohomology of $IC_{Y,\mathbb R}$.
Since $Y(\mathbb C)$ is a rational homology manifold, the canonical
identification $\mathbb R_Y[d]\simeq IC_{Y,\mathbb R}$ identifies that
group with $H^d_B(Y,\mathbb R)$. Under this identification the
self-duality is multiplication followed by the orientation
isomorphism $\mathbb R_Y[2d]\simeq\omega_Y$. After pushing to the
point the pairing is therefore cup product followed by evaluation
on $[Y]_{\mathrm{top}}$. It gives $B_{Y,\mathbb R}$ in even
dimension and an alternating pairing in odd dimension. Hence the
image of the right-hand side is
$\pi_{\mathbb R}(\chi_{\mathrm{PD},\mathbb R}(Y))$.

The two real Grothendieck--Witt classes have the same rank. For
$\chi_{\mathrm{PD},\mathbb R}(Y)$, this rank is $\chi_{\mathrm{top}}(Y)$
by Poincar\'e duality and Definition~\ref{PD-euler}. For
$\iota(\chi_B([Y]))$, the rank is the compactly supported topological
Euler characteristic, since the two additive maps agree on the
smooth proper generators by Lemma~\ref{rank}. This is
$\chi_{\mathrm{top}}(Y)$ by properness. Lemma~\ref{rank-witt-injective}
now gives the equality in $\widehat W(\mathbb R)$. The proof of
Theorem~\ref{prop:BittnerMap} puts $\chi_B([Y])$ in $SW(\mathbb Q)$,
and Lemma~\ref{sylvester} gives uniqueness of the lift.
\end{proof}

For the next two claims let $k$ be a field whose characteristic is not two. 
\begin{lemma}\label{powers} For every $\alpha\in k^*$ we have $a_n(\langle\alpha\rangle)=b_n(\langle\alpha\rangle)$ for every positive integer $n$ if and only if $[2]\cup[\alpha]=0$. 
\end{lemma}
\begin{proof} By definition it is clear that $a_n(\langle\alpha\rangle)=
b_n(\langle\alpha\rangle)$ for every positive integer $n$ if and only if 
$$\langle 2\rangle+\langle\alpha\rangle-\langle 1\rangle-\langle 2\alpha\rangle=0.$$
This is equivalent to $[2]\cup [\alpha]=0$ by Lemma 3.29 of \cite{PP2} on page 114.
\end{proof}
\begin{cor}\label{powers-agree} The arithmetic power structure is the same as the algebraic power structure on the ring $\widehat{W}(k)$ if and only if the cup product:
$$\cdot\cup[2]:H^1(k,\mathbb Z/2\mathbb Z)\to H^2(k,\mathbb Z/2\mathbb Z),\quad x\mapsto x\cup[2]\quad(\forall x\in H^1(k,\mathbb Z/2\mathbb Z))$$
with the Kummer class $[2]$ of $2$ is zero.
\end{cor}
\begin{proof} This is just Corollary 3.30 of \cite{PP2} on page 115, but we give the proof for the reader's convenience. Because $\widehat{W}(k)$ is generated as a group by the elements $\langle\alpha\rangle$, where $\alpha\in k^*$ is arbitrary, the two homomorphisms $a_*:\widehat{W}(k)\to 1+t\widehat{W}(k)[[t]]$ and $b_*:\widehat{W}(k)\to 1+t\widehat{W}(k)[[t]]$ are equal if and only if they are equal on each $\langle\alpha\rangle$. The claim now follows from Lemma \ref{powers} and the fact that $H^1(k,\mathbb Z/2\mathbb Z)$ is the image of the Kummer map. 
\end{proof}
\begin{cor}\label{power-agree-special} The two power structures $a_*$ and $b_*$ agree on $SW(\mathbb Q)$, and map $SW(\mathbb Q)$ into $1+tSW(\mathbb Q)[[t]]$.
\end{cor}
\begin{proof} Since $\langle 1\rangle$ and $\langle -1\rangle$ generate $SW(\mathbb Q)$ as a group, we may argue as in the proof of Corollary \ref{powers-agree} above to reduce the first claim to the fact that $[2]\cup[\alpha]=0$, when $\alpha=1$ or $\alpha=-1$. Since $[1]=0$, clearly $[2]\cup[1]=0$. Moreover
$$2\cdot1^2-1\cdot1^2=1=1^2,$$
so $[2]\cup[-1]=0$, too. In order to prove the second claim, it will be sufficient to verify it for $a_*$. Once more using that $\langle 1\rangle$ and $\langle -1\rangle$ generate $SW(\mathbb Q)$ as a group, the defining formula $a_n(\langle\pm1\rangle)=\langle(\pm1)^n\rangle$ proves the claim.  
\end{proof}

Write $S_n^{\mathrm{nf}}$ for McGarraghy's non-factorial
symmetric-power operation \cite[Definition~4.1]{McGarraghy}. The
one-dimensional formula and additivity identify it with $a_n$.
\begin{prop}\label{prop:smooth-proper-sym}
Let $X$ be a smooth proper complex variety whose symmetric powers exist
as varieties, as they do when $X$ is projective. For every $m\geq0$,
\[
 \chi_B([X^{(m)}])=S_m^{\mathrm{nf}}\bigl(\chi_B([X])\bigr)
 \qquad\text{in }\widehat W(\mathbb Q).
\]
\end{prop}
\begin{proof}
The symmetric powers of a disjoint union are the disjoint unions of
products of symmetric powers of its components. Since $\chi_B$ is a
ring homomorphism and $a_*=S_*^{\mathrm{nf}}$ takes sums to products,
it suffices to take $X$ connected. The zeroth symmetric power is a
point, and the connected zero-dimensional case is immediate. Assume
that $X$ has dimension $d>0$.

For $m\geq1$, put $Y=X^{(m)}$ and let $\pi:X^m\to Y$ be the quotient
by $S_m$. The proper variety $Y$ is a rational homology manifold by
\cite[Proposition~A1(iii)]{Br}. Proper base change and exactness of
invariants identify $(R\pi_*\mathbb R_{X^m})^{S_m}$ with $\mathbb R_Y$:
the fibres are finite $S_m$-orbits, and the invariant functions on each
orbit are the constants. Pullback and the K\"unneth isomorphism give
\[
 H^*_B(Y,\mathbb R)\simeq H^*_B(X^m,\mathbb R)^{S_m}
 \simeq \bigl(H^*_B(X,\mathbb R)^{\otimes m}\bigr)^{S_m},
\]
where permutations act on the tensor power with the Koszul signs.
On the open locus of distinct points $\pi$ has degree $m!$. Thus
$\pi_*[X^m]_{\mathrm{top}}=m![Y]_{\mathrm{top}}$, and under the
identification above the cup-product and trace pairing is the
restriction of the graded tensor pairing divided by $m!$.

Put $V=H^*_B(X,\mathbb R)$ with its cup-product and trace pairing.
To read the class of Definition~\ref{PD-euler} from this pairing,
consider a parity-graded real vector space $U=U_0\oplus U_1$ with
an orthogonal sum of a perfect symmetric pairing on $U_0$ and a
perfect alternating pairing on $U_1$. Put
\[
 e(U)=[U_0]-\tfrac12\dim(U_1)\mathbb H
 \qquad\text{in }\widehat W(\mathbb R),
\]
where $[U_0]$ uses its given pairing. For the cohomology of a proper
rational homology manifold, $e$ gives its real Poincar\'e duality
Euler characteristic. Indeed, even complementary degrees away from
the middle contribute hyperbolic planes, and the odd degrees
contribute $-\tfrac12\dim(U_1)\mathbb H$.
The class $e$ is additive for orthogonal sums and multiplicative
for graded tensor products. For multiplicativity, its rank is the
alternating dimension, which is multiplicative. In the even part
of a tensor product only the tensor of the two symmetric pairings
contributes to the signature. The tensor of two alternating pairings,
with the Koszul sign, is symmetric and isometric to its negative:
negating one vector in each symplectic pair of the first factor
reverses its pairing. Thus the signatures multiply as well, and
rank and signature determine the real Grothendieck--Witt class.

The averaging projector is self-adjoint for the graded tensor
pairing, so the pairing is perfect on the invariants. Decompose the
invariant tensors by the multiplicities of the orthogonal summands of $V$.
In an orthogonal sum $V=U\oplus W$, the part with $i$ factors from
$U$ and $j$ from $W$, with $i+j=m$, identifies by summing over
shuffles with
$(U^{\otimes i})^{S_i}\otimes(W^{\otimes j})^{S_j}$.
The pairings for different multiplicities are orthogonal. Distinct
choices of slots are also orthogonal and the shuffles preserve the
graded pairing, so on this summand the pairing is a positive
multiple of the graded tensor pairing. Such a multiple gives the
same class over $\mathbb R$. It follows that the generating series
of the classes $e((V^{\otimes m})^{S_m})$ is the product of the
series for the orthogonal summands of $V$.

Choose an orthogonal basis of $V_0$ and a symplectic basis of $V_1$.
An even line of pairing coefficient $c$ contributes
$\sum_{m\geq0}\langle c^m\rangle t^m=a_*(\langle c\rangle)$.
For an odd symplectic plane $P$ with basis $u,v$ and pairing
$B(u,v)=1$, the invariant tensor powers are its exterior powers.
The first contributes $e(P)=-\mathbb H$. The second is the even
line spanned by $u\otimes v-v\otimes u$. The two pure tensors
have zero self-pairing, and their cross-pairing is
$-B(u,v)B(v,u)=1$ by the Koszul sign. Hence the line has pairing
coefficient $-2$. Higher exterior powers vanish. Thus the plane contributes
\[
 1-\mathbb H t+\langle-1\rangle t^2
 = (1-\langle1\rangle t)(1-\langle-1\rangle t)
 =a_*(-\mathbb H).
\]
Combining the factors, and using the quotient pairing above, gives
\[
 \sum_{m\geq0}\chi_{\mathrm{PD},\mathbb R}(X^{(m)})t^m
   =a_*\bigl(e(V)\bigr)
   =a_*\bigl(\iota(\chi_B([X]))\bigr).
\]
Here the normalizing factor $1/m!$ is positive and hence leaves
the real class unchanged.

By Corollaries~\ref{image-special} and~\ref{power-agree-special},
$S_m^{\mathrm{nf}}(\chi_B([X]))$ belongs to $SW(\mathbb Q)$. Its real
scalar extension is the coefficient just computed, since $a_*$
commutes with extension of scalars by its formula on lines.
Lemma~\ref{lem:BP-lift-special} now identifies this special class
with $\chi_B([X^{(m)}])$.
\end{proof}
\begin{proof}[Proof of Theorem~\ref{main-c}]
The two maps $\chi_B\circ s_*$ and $b_*\circ\chi_B$ are homomorphisms
from the additive group of $K_0(\mathrm{Var}_{\mathbb C})$ to the
multiplicative group $1+t\widehat W(\mathbb Q)[[t]]$. By
\cite[Theorem~3.1]{Bittner}, it suffices to compare them on classes of
smooth projective varieties. For such an $X$, Proposition~\ref{prop:smooth-proper-sym}
gives, for every $n\geq 0$,
\[
 \chi_B([X^{(n)}])=S_n^{\mathrm{nf}}\bigl(\chi_B([X])\bigr)
 =a_n\bigl(\chi_B([X])\bigr)=b_n\bigl(\chi_B([X])\bigr).
\]
The last equality follows from Corollaries~\ref{image-special}
and~\ref{power-agree-special}. Equality on the generators proves
compatibility.
\end{proof}

\begin{rem}\label{rem:betti-hodge-powers}
Theorem~\ref{main-c} also follows quickly from the classical formula
for the Hodge--Deligne polynomials of symmetric powers.

Put $\epsilon=\langle-1\rangle$, so that $\epsilon^2=1$. Let
$E_c(X;u,v)=\sum_{p,q}c_{p,q}(X)u^pv^q$ be the compactly supported
Hodge--Deligne polynomial of a complex variety $X$, where
$c_{p,q}(X)=\sum_i(-1)^i h^{p,q}(H_c^i(X,\mathbb Q))$.
We claim that
\[
 \chi_B([X])=E_c(X;\epsilon,1)\qquad\text{in }SW(\mathbb Q).
\]
For smooth projective $X$, the rank of $E_c(X;\epsilon,1)$ is
$E_c(X;1,1)=\chi_{\mathrm{top}}(X)$. Its signature is
$E_c(X;-1,1)=\sum_{p,q}(-1)^q h^{p,q}(X)=\sigma(X)$, by
Hirzebruch's signature formula \cite{Hirzebruch}. These are the rank
and signature of $\chi_B([X])$ by \eqref{eq:rank-signature-Betti}.
Both classes lie in $SW(\mathbb Q)$, on which rank and signature
determine the class by Lemma~\ref{sylvester}. Both sides are additive,
so Bittner's theorem \cite[Theorem~3.1]{Bittner} gives the claim for
all complex varieties.

For smooth projective $X$, the symmetric power formula
\cite[Proposition~4]{GZLMH} reads
\[
 \sum_{n\geq0}E_c(X^{(n)};u,v)t^n
   =\prod_{p,q}(1-u^pv^qt)^{-c_{p,q}(X)}.
\]
Writing $\chi_B([X])=a+b\epsilon$, the specialization
$(u,v)=(\epsilon,1)$ groups the factors according to the parity of $p$.
It gives
\[
 \sum_{n\geq0}\chi_B([X^{(n)}])t^n
   =(1-t)^{-a}(1-\epsilon t)^{-b}
   =b_*\bigl(\chi_B([X])\bigr).
\]
For the last equality, Corollary~\ref{power-agree-special} identifies
$b_*$ with $a_*$ on $SW(\mathbb Q)$, and the formula for $a_*$ on
the two line classes gives the indicated factors. As in the proof
above, the two series maps take sums to products, so equality on
smooth projective generators gives the theorem.
\end{rem}

\section{Intersection cohomology and symmetric powers}
\label{sec:IH-symmetric-powers}

We begin with the well-definedness of the intersection cohomology Euler characteristic.
We then compute it on symmetric powers of smooth projective
varieties and deduce Theorem~\ref{main-b}, assuming Theorem~\ref{main-a}.
\begin{defn} Let $X$ be a proper variety of equidimension $n$ over a field $k$ of characteristic zero. Write $p:X\to\operatorname{Spec}k$ and let $\omega_X=p^!k$ be the dualizing complex in the algebraic de Rham realization.  Set $\mathbb D_XF=R\mathcal Hom(F,\omega_X)$.  On the smooth locus of $X$, the usual orientation gives a self-duality of $IC_X$.  Duality preserves intermediate extension, so this extends uniquely to an isomorphism $d_X:IC_X\xrightarrow{\sim}\mathbb D_XIC_X$; see
\cite[Remark~1.1.3]{dCM-Aspects} and \cite{HTT}.  Evaluation after $d_X$
gives $IC_X\otimes^{\mathbf L}IC_X\to\omega_X$.  The trace for the proper
map $p$ is a map $R\Gamma(X,\omega_X)\to k$.  Define
$$B_X^i:IH^i(X/k)\times IH^{2n-i}(X/k)\longrightarrow k.$$
by applying this evaluation map and then the trace.  All these maps are
defined over $k$, without an embedding of $k$ into $\mathbb C$.
Proper duality makes $B_X^i$ perfect.  If $X$ is smooth, it is cup
product followed by the usual algebraic de Rham trace, which sends the
class of a zero-cycle to its degree.
\end{defn}
\begin{lemma}\label{natural}
Let $r:Y\to X$ be a projective resolution of singularities, with $Y$
smooth and proper, and let $\eta$ be an $r$-ample class.  The pairing
$$
 (a,b)\longmapsto
 \mathrm{Tr}_Y\bigl(r_\eta^*(a)\cup r_\eta^*(b)\bigr)
 \qquad(a,b\in IH^n(X/k))
$$
coincides with $B_X^n$, and hence with the pairing constructed in the
introduction.  In particular, it is non-degenerate and independent of
the choices of $r$ and $\eta$.
\end{lemma}
\begin{proof}
First let $k=\mathbb C$.  For a dense smooth open set over which $r$ is
an isomorphism, Deligne's map $g_\eta:IC_X\to Rr_*IC_Y$ restricts to the
identity and induces $r_\eta^*$ on cohomology; see
\cite{DeligneDerived} and \cite[Corollary~2.8.2]{dCM-Aspects}.
The proof of \cite[Theorem~3.1.1]{dCM-Aspects} identifies the
self-duality of $IC_X$ with the restriction, through $g_\eta$, of the
self-duality of $IC_Y$.  On smooth $Y$ the latter is cup product followed
by $\mathrm{Tr}_Y$.  This proves, over $\mathbb C$,
$$
B_X^n(a,b)=\mathrm{Tr}_Y\bigl(r_\eta^*(a)\cup r_\eta^*(b)\bigr).
$$
The cited theorem uses rational Betti cohomology.  Here its comparison
with algebraic de Rham cohomology includes the usual Tate twist in top
degree, so that the two trace maps agree; see
\cite[\S1]{DeligneHodgeCycles}.

Now let $k$ be arbitrary.  Choose a subfield $k_0\subset k$, finitely
generated over $\mathbb Q$, over which $X$, $Y$, $r$ and the relative
ample line bundle representing $\eta$ are defined.  After enlarging
$k_0$, their models $X_0$, $Y_0$, $r_0$ and $\eta_0$ have the same
properties, and their base changes to $k$ are the given data.  Both
bilinear forms in the lemma are obtained by extension of scalars from
forms on $IH^n(X_0/k_0)$: intermediate extension commutes with field
extension, while Deligne's map, duality, cup product and trace commute
with the same extension (see \cite{DeligneDerived,HTT}).
Choose an embedding $\sigma:k_0\hookrightarrow\mathbb C$.  The
preceding complex case says that the two forms over $k_0$ become equal
after extension along $\sigma$.  Because $k_0\hookrightarrow\mathbb C$
is faithfully flat, they were already equal over $k_0$.  Extending
scalars to $k$ proves the formula.  For reducible $X$ the same argument
applies to each component.  Perfection of $B_X^n$ now gives
non-degeneracy, and its intrinsic definition gives independence of
$r$ and $\eta$.
\end{proof}
\begin{lemma}\label{odd-even} The duality pairing of $X$ is alternating, when $n$ is odd, and it is symmetric, when $n$ is even. 
\end{lemma}
\begin{proof} Let $r:Y\to X$ be a resolution of singularities. Then $\langle\cdot,\cdot\rangle_Y$ is alternating, when $n$ is odd, and it is symmetric, when $n$ is even. Therefore the same holds for $\langle\cdot,\cdot\rangle_X$ by Lemma \ref{natural}. 
\end{proof}
\medskip

\begin{defn} We say that a variety $X$ over $k$ has only finite quotient singularities if $X$ is a union of open subsets of the form $Y/G$, where $G$ is a finite group acting on a smooth affine $Y$.
\end{defn}
\begin{prop}\label{quotient_sing}
Assume that $X$ is of pure dimension $n$ and has finite quotient
singularities. Then $X$ is rationally smooth. In particular,
$IH^*(X/k)$ identifies canonically with the cohomology of the
unshifted constant object in the algebraic de Rham realization.
\end{prop}
\begin{proof}
Over $\mathbb C$, finite quotients of smooth varieties are rationally
smooth by \cite[Proposition~A1(iii)]{Br}. For general $k$ of
characteristic zero, descend the affine quotient charts to a finitely
generated subfield of $k$ and embed it in $\mathbb C$. The criterion
in Remark~\ref{rem:rational-smoothness-base-change} gives the result
over $k$. The cohomological identification is the one induced by the
canonical morphism in Definition~\ref{geometric-rational-smoothness}.
\end{proof}

\begin{thm}\label{jesse}
Let $k$ contain the algebraic closure of $\mathbb Q$, and let $X$ be
smooth, projective and of pure dimension over $k$. For every $m\geq0$,
\[
 \chi_{IH}(X^{(m)})=a_m\bigl(\chi_{mot}(X)\bigr).
\]
\end{thm}
\begin{proof}
The argument parallels the proof of Proposition~\ref{prop:smooth-proper-sym}.
We identify the duality pairing on the symmetric power with the pairing
on invariant tensors and decompose according to the multiplicities of
the orthogonal summands.

The case $m=0$ is the point. If $X$ has dimension zero, it and all its
symmetric powers are finite \'etale. The formula follows from
\cite[Corollary~4.30]{PP2}, since $\chi_{IH}=\chi_{mot}$ for finite
\'etale schemes and $a_*=b_*$ by Remark~\ref{alg=ar}.

Suppose $X$ has dimension $d>0$ and $m\geq1$. Put $Y=X^{(m)}$ and
let $\pi:X^m\to Y$ be the quotient by $S_m$. The projective variety
$X^m$ has an $S_m$-invariant affine neighbourhood of each orbit,
obtained by intersecting the translates of an affine neighbourhood of
the orbit. Thus $Y$ has finite quotient singularities, and
Proposition~\ref{quotient_sing} identifies its intersection cohomology
with the cohomology of the constant object. Pullback and the
K\"unneth isomorphism give
\[
 IH^*(Y/k)\simeq H_{dR}^*(X^m/k)^{S_m}
 \simeq \bigl(H_{dR}^*(X/k)^{\otimes m}\bigr)^{S_m},
\]
where permutations act on the tensor power with the signs prescribed
by the cohomological degrees. Under this isomorphism the duality pairing
on $Y$ is the restriction of the cup-product and trace pairing of $X^m$
divided by $m!$.

To verify these assertions, first work over $\mathbb C$. The unit map
from the constant sheaf on $Y$ to the invariant part of the derived
direct image of the constant sheaf on $X^m$ is an isomorphism: the
fibres are finite $S_m$-orbits, and taking invariants is exact in
characteristic zero. The trace identity follows by pushing forward
the fundamental class. The open locus of distinct points is dense
in every component, and $\pi$ has degree $m!$ there. The comparison
with algebraic de Rham cohomology respects pullback, products and the
normalized traces, as in Lemma~\ref{natural}. For arbitrary $k$, these
maps and identities descend to a finitely generated subfield and can
be checked after an embedding into $\mathbb C$.

Write $V=H_{dR}^*(X/k)$ with its graded cup-product and trace pairing.
If $d$ is even, diagonalize the pairing in degree $d$, with
one-dimensional summands of coefficients $c_1,\ldots,c_r$. If $d$ is
odd, take $r=0$. Let $W$ be the graded orthogonal complement of these
summands in $V$. Dual bases in complementary degrees, and a symplectic
basis in the middle degree if $d$ is odd, express the pairing on $W$
over $\mathbb Q$. Put $e=\dim W^{\mathrm{even}}-\dim W^{\mathrm{odd}}$.
Since all nonzero rational numbers are squares in $k$, the class
obtained from $W$ by the formula for $\chi_{IH}$ is $e\langle1\rangle$.
Indeed, the middle symmetric form defined over $\mathbb Q$ becomes
diagonal with entries $1$, and $\mathbb H=2\langle1\rangle$ over $k$.
Consequently
\[
 \chi_{mot}(X)=\chi_{IH}(X)=e\langle1\rangle+
       \sum_{i=1}^r\langle c_i\rangle.
\]
Here the smooth projective comparison is
\cite[Theorem~2.9]{PP1}.

The invariant tensors split orthogonally according to the multiplicities
$m_i$ of the $r$ even one-dimensional summands. For a fixed tuple, put
$j=m-\sum_i m_i$. Symmetrizing tensors with these multiplicities
identifies the summand, up to an even degree shift, with
$(W^{\otimes j})^{S_j}$. Its pairing is $\prod_i c_i^{m_i}$ times a
pairing defined over $\mathbb Q$: after this factor is removed, both
the graded permutations and the normalization $1/m!$ are rational.
Its contribution is therefore $e_j\langle\prod_i c_i^{m_i}\rangle$,
where $e_j$ is the alternating dimension of $(W^{\otimes j})^{S_j}$.
Even generators give symmetric powers and odd generators give exterior
powers, so
\[
 \sum_{j\geq0}e_jt^j
 =(1-t)^{-\dim W^{\mathrm{even}}}(1-t)^{\dim W^{\mathrm{odd}}}
 =(1-t)^{-e}.
\]
Combining these contributions gives
\[
 \sum_{m\geq0}\chi_{IH}(X^{(m)})t^m
 = (1-t)^{-e}\prod_{i=1}^r
       \left(\sum_{m_i\geq0}\langle c_i^{m_i}\rangle t^{m_i}\right)
 = a_*\bigl(\chi_{mot}(X)\bigr),
\]
by the defining identities for $a_*$. Here $(1-t)^{-e}$ is viewed in
$\widehat W(k)[[t]]$ via $1\mapsto\langle1\rangle$.
\end{proof}

\begin{proof}[Proof of Theorem~\ref{main-b} assuming Theorem~\ref{main-a}]
Since $2$ is a square in $k$, the formulas on one-dimensional quadratic
forms give $a_*=b_*$, as in Remark~\ref{alg=ar}. The two maps
$a_*\circ\chi_{mot}$ and $\chi_{mot}\circ s_*$ are homomorphisms
from the additive group of $K_0(\mathrm{Var}_k)$, so by
\cite[Theorem~3.1]{Bittner} it suffices to compare them on smooth
projective generators of pure dimension. For such an $X$, every
$X^{(m)}$ is proper and rationally smooth by the quotient description
in the proof of Theorem~\ref{jesse}. Theorem~\ref{main-a} identifies
$\chi_{mot}(X^{(m)})$ with $\chi_{IH}(X^{(m)})$, and
Theorem~\ref{jesse} identifies the latter with
$a_m(\chi_{mot}(X))$. The equality for every $m$ proves the
compatibility.
\end{proof}

\begin{example}\label{blowup}
Let $a\in\mathbb Q^*$ be such that $L=\mathbb Q(\sqrt{-a})$ is a quadratic
extension and
$$
 [2]\cup[a]\neq 0\qquad\text{in }H^2(\mathbb Q,\mathbb Z/2\mathbb Z).
$$
Let $Z=\operatorname{Spec}(L)\hookrightarrow\mathbb P^2_{\mathbb Q}$ be a
closed point of degree two, and put
$$
 X=\operatorname{Bl}_{Z}(\mathbb P^2_{\mathbb Q}).
$$
Then the motivic Euler characteristic of the symmetric square of $X$ is
given by the arithmetic power structure, but not by the algebraic power
structure:
$$
 \chi_{mot}(X^{(2)})=b_2\bigl(\chi_{mot}(X)\bigr)
 \neq a_2\bigl(\chi_{mot}(X)\bigr).
$$
Indeed, the blow-up relation in $K_0(\mathrm{Var}_{\mathbb Q})$ gives
$$
 [X]=[\mathbb P^2]+\bigl([\mathbb P^1]-1\bigr)[Z]
     =[\mathbb P^2]+[\mathbb A^1][Z].
$$
Thus $X$ is $K_0$-\'{e}tale linear in the terminology of \cite{PRV},
so by \cite[Theorem~4.8]{PRV} the variety $X$ is symmetrisable, which
means that it satisfies the equation in Conjecture~\ref{power}.
It follows that
$$
 \chi_{mot}(X^{(2)})=b_2\bigl(\chi_{mot}(X)\bigr).
$$

We now compute $\chi_{mot}(X)$. We have
$$
 \chi_{mot}(\mathbb P^2)
 =\langle1\rangle+\langle-1\rangle+\langle1\rangle,
 \qquad
 \chi_{mot}(\mathbb A^1)=\langle-1\rangle.
$$
Moreover, the motivic Euler characteristic of the quadratic point is its
trace form. With respect to the basis $1,\sqrt{-a}$ of $L/\mathbb Q$, this
form is
$$
 \chi_{mot}(Z)=\operatorname{Tr}_{L/\mathbb Q}\langle1\rangle
 =\langle2\rangle+\langle-2a\rangle.
$$
Consequently, if $q=\chi_{mot}(X)$, then
$$
 q=\langle1\rangle+\langle-1\rangle+\langle1\rangle
   +\langle-2\rangle+\langle2a\rangle.
$$

Set $d_2=b_2-a_2$. The defining identities for a power structure imply
that $d_2:\widehat W(\mathbb Q)\to\widehat W(\mathbb Q)$ is additive. For
$u\in\mathbb Q^*$ we have
$$
 d_2(\langle u\rangle)
 =\langle2\rangle+\langle u\rangle-\langle1\rangle-\langle2u\rangle
 =:t_u.
$$
Since $t_1=t_{-1}=0$, by Corollary~\ref{power-agree-special}, we obtain
$$
 d_2(q)=t_{-2}+t_{2a}.
$$
After passing to the Witt ring, $t_u$ lies in the square of the fundamental
ideal, and its image under the Clifford invariant
$$
 I^2(\mathbb Q)\longrightarrow H^2(\mathbb Q,\mathbb Z/2\mathbb Z)
$$
is $[2]\cup[u]$; this is the computation used in Lemma~3.29 of
\cite{PP2}. Therefore the image of $d_2(q)$ is
\begin{align*}
 [2]\cup[-2]+[2]\cup[2a]
   &=[2]\cup[-a]\\
   &=[2]\cup[a],
\end{align*}
where we used $[2]\cup[-1]=0$, as in the proof of
Corollary~\ref{power-agree-special}. This class is non-zero by assumption,
so $d_2(q)\neq0$. Hence
$$
 b_2\bigl(\chi_{mot}(X)\bigr)
 \neq a_2\bigl(\chi_{mot}(X)\bigr).
$$

{ We now compare both power structure values with
$\chi_{IH}(Y)$, where $Y=X^{(2)}$.} It is projective and has finite quotient singularities,
so it is rationally smooth by Proposition~\ref{quotient_sing}.
In the middle de Rham pairing of $X$, the hyperplane class has
coefficient $1$ and the blow-up formula gives the negative trace
pairing of $L/\mathbb Q$ on its orthogonal complement. Take an
orthogonal basis $v_1,v_2,v_3$ with coefficients
$c_1=1$, $c_2=-2$, $c_3=2a$, and generators $u,w$ in degrees $0,4$
with $\mathrm{Tr}_X(u\cup w)=1$.
The identification with invariant tensors in the proof of
Theorem~\ref{jesse} applies here over $\mathbb Q$, with the pairing
divided by the degree $2$ of $X^2\to Y$. In middle degree the tensors
$u\otimes w+w\otimes u$, $v_i\otimes v_i$, and
$v_i\otimes v_j+v_j\otimes v_i$ for $i<j$ form an orthogonal basis.
Their pairing coefficients are $1$, $c_i^2/2$, and $c_ic_j$,
respectively. In degrees $0,1,2,3$ the dimensions are $1,0,3,0$, so
\[
 \chi_{IH}(Y)=4\mathbb H+\langle1\rangle+3\langle2\rangle
              +\sum_{i<j}\langle c_ic_j\rangle.
\]
{
Using $q=\mathbb H+\sum_i\langle c_i\rangle$ and the defining
identities for $a_*$, we obtain
\begin{align*}
 a_2(q)
 &=a_2(\mathbb H)+3\mathbb H+3\langle1\rangle
     +\sum_{i<j}\langle c_ic_j\rangle\\
 &=4\mathbb H+4\langle1\rangle+\sum_{i<j}\langle c_ic_j\rangle.
\end{align*}
Here $a_2(\mathbb H)=\mathbb H+\langle1\rangle$ and
$\mathbb H\langle c_i\rangle=\mathbb H$.
Since $2\langle2\rangle=2\langle1\rangle$ by the change of basis
$(e_1+e_2,e_1-e_2)$ in $2\langle1\rangle$, comparison gives
\[
 \chi_{IH}(Y)-a_2(q)=\langle2\rangle-\langle1\rangle\ne0.
\]
The correction comes from the factor $1/2$ in the quotient pairing.
We already know that $\chi_{mot}(Y)=b_2(q)$. The formula above gives
$d_2(q)=t_{2a}=\langle2\rangle+\langle2a\rangle-\langle1\rangle-\langle a\rangle$,
since $t_{-2}=0$. Consequently
\begin{align*}
 \chi_{IH}(Y)-\chi_{mot}(Y)
 &=\bigl(\chi_{IH}(Y)-a_2(q)\bigr)-d_2(q)\\
 &=\langle a\rangle-\langle2a\rangle\ne0.
\end{align*}
Witt cancellation gives both inequalities, since $2$ is not a square
in $\mathbb Q$. Together with $d_2(q)\ne0$, they show that the three
classes $\chi_{IH}(Y)$, $a_2(q)$ and $b_2(q)=\chi_{mot}(Y)$ are
pairwise different in $\widehat W(\mathbb Q)$.

The description by invariant cohomology, including division of the
pairing by $2$, holds over every field of characteristic zero.
The proof of Theorem~\ref{jesse} uses $\overline{\mathbb Q}\subset k$
when it replaces quadratic forms defined over $\mathbb Q$ by multiples
of $\langle1\rangle$ determined by their ranks, and removes the rational
factors arising from symmetrization and the quotient trace.}
\end{example}

\section{The case of algebraic de Rham cohomology}\label{sec:dR-comparison}

We now prove Theorem~\ref{main-a}. We first establish the comparison
over finitely generated extensions of $\mathbb C$, then descend the
identity to fields containing $\overline{\mathbb Q}$.

\begin{defn}\label{dR-euler}
Let $T$ be a smooth proper variety of pure dimension $d$ over a
characteristic-zero field $F$. Define its de Rham Euler characteristic
$\chi_{dR}(T)\in\widehat W(F)$ by the formula for $\chi_{IH}(T)$, using
$H^i_{dR}(T/F)$ in place of $IH^i(T/F)$ and the middle pairing given by
cup product followed by the de Rham trace. For a smooth proper variety
of mixed dimension, sum over its connected components.
\end{defn}

\begin{lemma}\label{motivic-equals-dR-smooth}
Let $T$ be smooth and proper over a characteristic-zero field $F$. Then
\[
 \chi_{mot}(T)=\chi_{dR}(T)\qquad\text{in }\widehat W(F).
\]
\end{lemma}
\begin{proof}
On smooth projective varieties the equality follows from
\cite[Theorem~2.9]{PP1}. To extend it to smooth proper varieties,
we first verify the blow-up relation for $\chi_{dR}$.

Let $\widetilde T$ be the blow-up of $T$ along a smooth closed
subvariety $Y$, with exceptional divisor $E=\mathbb P(N_{Y/T})$
and projection $\rho:E\to Y$. By additivity on connected components and
successive blow-ups along disjoint centres, we may take $T$ and $Y$
connected. We consider codimension $c\ge2$, since the relations for
an empty centre, a whole component, and a divisor are immediate.
Write $\xi=c_1(\mathcal O_E(1))$. The de Rham blow-up and projective
bundle decompositions give $c-1$ shifted copies of the cohomology
of $Y$ in addition to that of $T$ for $\widetilde T$, and $c$ shifted
copies for $E$. All shifts are even. Since the rank of $\chi_{dR}$
is the alternating sum of de Rham dimensions, this proves the
relation on ranks.

For the Witt classes, write $w(A)=\pi_F(\chi_{dR}(A))$. The calculation
in the proof of Theorem~\ref{prop:BittnerMap} applies to the de Rham
pairing on the blow-up. The cohomological decomposition uses the
Gysin map of $E\hookrightarrow\widetilde T$ and powers of $\xi$,
and the same self-intersection and projection formulas apply. These
identities of cohomology maps can also be checked by spreading out
to a finitely generated subfield and using de Rham--Betti comparison.
Thus, if $\dim T$ is even, $w(\widetilde T)-w(T)$ is $-w(Y)$ for
even $c$ and zero for odd $c$. The same identity holds if $\dim T$
is odd, since both classes on the left vanish and $\dim Y$ is odd
when $c$ is even.

For $E$ itself, the projective bundle summands have indices
$0\le i\le c-1$. In its middle pairing
when $\dim E$ is even, the summands indexed by $i,j$ pair to zero
for $i+j<c-1$, and for $i+j=c-1$ their pairing is that of $Y$, since
$\rho_*(\xi^{c-1})=1$. The sum with $i<(c-1)/2$ is isotropic.
Pairing it with its dual leaves only the summand indexed by
$(c-1)/2$ when $c$ is odd. Hence $w(E)=w(Y)$ for odd $c$ and
$w(E)=0$ for even $c$. If $\dim E$ is odd, these formulas still hold,
since $\dim Y$ is then odd when $c$ is odd. Consequently
\[
 w(\widetilde T)-w(E)=w(T)-w(Y).
\]
By Lemma~\ref{rank-witt-injective}, the relation on ranks and the
relation in the Witt group give the blow-up relation in
$\widehat W(F)$.

We now prove the equality for smooth proper varieties by induction on
dimension. In dimension zero every proper variety is projective.
By additivity on connected components, we may take $T$ integral.
Hironaka's version of Chow's lemma \cite[\S3]{GonzalezKaru} gives
a sequence
\[
 T=T_0 \longleftarrow T_1 \longleftarrow \cdots
 \longleftarrow T_N=P
\]
of blow-ups along smooth closed centres, with $P$ smooth and
quasi-projective over $F$. Since $P$ is proper over $F$, it is
projective.

At each step the centre and the exceptional divisor are smooth
proper varieties of smaller dimension, so their de Rham and
motivic Euler characteristics agree by induction. The blow-up
relation just proved for $\chi_{dR}$ and the scissor relation for
$\chi_{mot}$ therefore give
\[
 \chi_{dR}(T_{i+1})-\chi_{mot}(T_{i+1})
 =\chi_{dR}(T_i)-\chi_{mot}(T_i).
\]
The difference vanishes for $P$, hence also for $T$.
\end{proof}

\begin{notn}\label{notn:generic-RH}
Let $S$ be a smooth integral complex algebraic variety, put
$K=\mathbb C(S)$, and write $b=\dim S$. We use
$\Omega_{\mathbb R}(S)$ from Definition~\ref{real-cobordism} and the real
Brasselet--Sch\"urmann--Yokura map $sd_S$ of
\eqref{eq:sd-smooth-source}. For every non-empty Zariski open
$U\subset S$, let $\operatorname{Loc}_{\mathbb C}(U^{\mathrm{an}})$
be the category of finite-rank complex local systems, and let
$\operatorname{Conn}_{\mathrm{reg}}(U)$ be the category of algebraic
vector bundles on $U$ with integrable connection regular at infinity.
We write
\[
 \operatorname{RH}_U:
 \operatorname{Loc}_{\mathbb C}(U^{\mathrm{an}})
 \longrightarrow\operatorname{Conn}_{\mathrm{reg}}(U)
\]
for a quasi-inverse of Deligne's horizontal-sections equivalence
$(E,\nabla)\mapsto\ker(\nabla^{\mathrm{an}})$
\cite[Corollary~5.3.10]{HTT}.
\end{notn}

\begin{prop}\label{generic-dR-realization}
There is a generic de Rham realization homomorphism
$$
 \operatorname{DR}_{\eta}:
 \varinjlim_{\emptyset\ne U\subset S}\Omega_{\mathbb R}(U)
 \longrightarrow W(K)
$$
such that, for every $\alpha\in K_0(\operatorname{Var}/S)$,
\begin{equation}\label{eq:generic-dR-sd}
 \operatorname{DR}_{\eta}\bigl(sd_S(\alpha)|_U\bigr)
 =\pi_K\bigl(\chi_{mot}(\alpha_\eta)\bigr).
\end{equation}
Here $U$ is any sufficiently small non-empty open subset of $S$, and
$\alpha_\eta$ denotes the generic fiber of $\alpha$.
\end{prop}
\begin{proof} Use the perverse-sheaf presentation of Definition~\ref{real-cobordism}. We define the map separately on the two summands
$\Omega^+_{\mathbb R}(U)$ and $\Omega^-_{\mathbb R}(U)$ and extend it
additively to their direct sum $\Omega_{\mathbb R}(U)$.
Fix a generator of $\Omega^\epsilon_{\mathbb R}(U)$, with
$\epsilon\in\{1,-1\}$, represented by a perverse sheaf with a perfect
$\epsilon$-symmetric pairing. After shrinking $U$, this perverse sheaf
has the form $L[b]$ for a real local system $L$. Put $L_{\mathbb C}=L\otimes_{\mathbb R}\mathbb C$ and
\[
 (E,\nabla)=\operatorname{RH}_U(L_{\mathbb C}).
\]
The analytic de Rham complex satisfies
\[
 \Omega^\bullet_{U^{\mathrm{an}}}(E^{\mathrm{an}})[b]
 \simeq L_{\mathbb C}[b],
\]
which is the perverse normalization of the Riemann--Hilbert
correspondence in \cite[Theorem~7.2.5]{HTT}. The complex orientation
identifies the Verdier dual of $L_{\mathbb C}[b]$ with
$L_{\mathbb C}^{\vee}[b]$, and this corresponds to the dual connection
by \cite[Proposition~4.7.9]{HTT}.
Removing the shift from a perfect $\epsilon$-symmetric Verdier pairing
therefore gives a perfect $\epsilon(-1)^b$-symmetric pairing
$q:L\otimes_{\mathbb R}L\to\mathbb R_U$.
The factor $(-1)^b$ comes from interchanging two factors shifted
by $[b]$.

The equivalence $\operatorname{RH}_U$ respects tensor products and sends
$\mathbb C_U$ to $(\mathcal O_U,d)$, so applying it to
$q\otimes_{\mathbb R}\mathbb C$ gives a horizontal pairing
\[
 q_E:E\otimes_{\mathcal O_U}E\longrightarrow\mathcal O_U.
\]
Take its generic fiber $(E_\eta,q_{E,\eta})$ over $K$. The pairing $q_E$ has symmetry sign $\epsilon(-1)^b$. Define $\operatorname{DR}_{\eta}$ on this generator to be
$[E_\eta,q_{E,\eta}]\in W(K)$ when $\epsilon(-1)^b=1$, and zero
when $\epsilon(-1)^b=-1$. For a class with components in both
$\Omega^+_{\mathbb R}(U)$ and $\Omega^-_{\mathbb R}(U)$, take the sum
of the images of its two components. Exactness of $\operatorname{RH}_U$ and its compatibility with duals carry an isotropic local subsystem and its orthogonal
quotient to the corresponding algebraic subbundle and quotient.
Taking generic fibers preserves these operations. Thus the
construction respects the defining relations of
$\Omega_{\mathbb R}(U)$. The horizontal-sections equivalence commutes
with restriction to smaller open sets, as does taking the generic
fiber. Hence the construction defines the asserted homomorphism.

It remains to prove \eqref{eq:generic-dR-sd}. By the relative Bittner
presentation \cite[Theorem~5.1]{Bittner}, it suffices to consider a
class $[g:Z\to S]$ with $Z$ smooth over $\mathbb C$ and $g$ proper.
After shrinking $S$, the components of $Z$ that do not dominate $S$
disappear. Generic smoothness and properness then let us shrink $S$
further so that $g$ is smooth and proper. The formula
\eqref{eq:sd-smooth-source} gives
$$
 sd_S([Z\to S])=
 [Rg_*\mathbb R_Z[\dim Z],S_Z].
$$
For a component of $Z$ of relative dimension $d$, the degree-zero
perverse cohomology of this direct image is $(R^dg_*\mathbb R_Z)[b]$.
On removing $[b]$, its pairing is the fiberwise middle cup product
followed by the trace. After complexification, the construction
above gives the algebraic connection
$\operatorname{RH}_S(R^dg_*\mathbb C_Z)$.
Relative algebraic de Rham--Betti comparison and compatibility with
proper direct image \cite[Theorem~7.1.1]{HTT} identify its underlying
bundle with $H^d_{dR}(Z/S)$, and hence its generic fiber with
$H^d_{dR}(Z_\eta/K)$. Compatibility with cup product and trace
identifies the transported pairing with the de Rham pairing, with
the trace comparison normalized as in Lemma~\ref{natural}. Consequently
$$
 \operatorname{DR}_{\eta}\bigl(sd_S([Z\to S])\bigr)
 =\pi_K\bigl(\chi_{dR}(Z_\eta)\bigr).
$$
Lemma \ref{motivic-equals-dR-smooth} identifies the right hand side with
$\pi_K(\chi_{mot}(Z_\eta))$.  Additivity and the relative Bittner relations
now prove the proposition.
\end{proof}

\begin{lemma}\label{spread-rational-smoothness}
Let $Y/K$ be proper and geometrically rationally smooth of pure
dimension $n$. After shrinking $S$, there is a proper flat model
$f:\mathcal Y\to S$ with generic fiber $Y$ such that
\begin{enumerate}[(i)]
\item $f^{\mathrm{an}}$ is locally topologically trivial, and its
fibers and $\mathcal Y(\mathbb C)$ are rational homology manifolds.
\item Let $E$ be the algebraic vector bundle with regular integrable
connection corresponding to the local system $R^nf_*\mathbb C_{\mathcal Y}$
on $S(\mathbb C)$. Its generic fiber $E_\eta$ identifies with
$IH^n(Y/K)$. Under this identification the pairing on $E_\eta$ obtained
from the fiberwise cup-product and trace pairing agrees with the
intersection pairing up to a nonzero scalar in $\mathbb C$.
\end{enumerate}
\end{lemma}
\begin{proof}
Spread out $Y$ and shrink $S$ to obtain a proper flat model with
geometrically reduced fibers of pure dimension $n$. On the dense open
stratum of an algebraic Whitney stratification for $f$, the map
$f^{\mathrm{an}}$ is locally topologically trivial
\cite[Theorem~3.2.3]{dCM-HodgeDT}. Replace $S$ by this stratum.

Choose a model $f_0:\mathcal Y_0\to S_0$ of $f$ over a finitely
generated subfield $k_0\subset\mathbb C$. The function field
$K_0=k_0(S_0)$ embeds into $\mathbb C$ over $k_0$. Such an embedding
defines a point $s\in S(\mathbb C)$ lying over the generic point of $S_0$.
Thus $\mathcal Y_s$ and $Y$ are obtained from the same generic fiber
of $f_0$ by extension of scalars to $\mathbb C$ and $K$, respectively.
By Remark~\ref{rem:rational-smoothness-base-change}, rational smoothness
of $Y$ descends to the fiber over $K_0$ and then holds for the fiber
at $s$. Its complex points form a rational homology manifold by the
same remark. Since $S(\mathbb C)$ is connected and $f^{\mathrm{an}}$ is
locally trivial, all its fibers are rational homology manifolds. Locally
the total space is a product of such a fiber and an open set in the
complex manifold $S(\mathbb C)$. This proves (i).

For (ii), choose a projective resolution $r_\eta:Z\to Y$ and spread
it out to $r:\mathcal Z\to\mathcal Y$. Shrink $S$ so that
$g=f\circ r:\mathcal Z\to S$ is smooth and proper. Pullback along $r$
gives a map $R^nf_*\mathbb C_{\mathcal Y}\to R^ng_*\mathbb C_{\mathcal Z}$
of local systems. Under Riemann--Hilbert and smooth proper de Rham--Betti
comparison, this is an algebraic bundle map
\[
 \lambda:E\longrightarrow H^n_{dR}(\mathcal Z/S).
\]
Choose $k_0$ anew as a finitely generated field of definition for this
entire diagram, including $\lambda$. As in (i), an embedding of the
resulting $K_0$ into $\mathbb C$ over $k_0$ gives a point $s$ above the
generic point of the model of $S$. The map $r_s$ is a projective
resolution of $\mathcal Y_s$,
since it is obtained from the resolution over $K_0$ by extension of scalars.
At $s$, Betti comparison identifies the image of $\lambda_s$ with the
image of the injection from $IH^n(\mathcal Y_s/\mathbb C)$ given by
Lemma~\ref{natural}. Indeed, for a rationally smooth target the map from
the intersection complex to the direct image of the shifted constant
sheaf of the resolution is ordinary pullback. By adjunction, a map
between these complexes is given by a locally constant function on the
resolution, determined by its restriction over the dense open set
where $r_s$ is an isomorphism. Faithful flatness of
$K_0\hookrightarrow\mathbb C$ therefore shows that the bundle map on the
fiber over $K_0$ is injective and has image equal to that of the
intersection cohomology injection there. Extending scalars to $K$
identifies $E_\eta$ with $IH^n(Y/K)$ inside $H^n_{dR}(Z/K)$.

The complex orientations give the trace maps on the fibers, hence the
cup-product and trace pairing on the local system in (ii). The trace is
locally constant, as the orientations on the smooth locus of $f$
are induced by those of the base and the total space. At $s$, pullback
preserves the fiber pairings because $r_s$ sends the fundamental class
of $\mathcal Z_s$ to that of $\mathcal Y_s$. The pairings are maps of
local systems, so equality at $s$ identifies the pairing on $E$ with
the restriction of the pairing for $g$ after Riemann--Hilbert. Relative
comparison for the smooth proper map $g$ carries its pairing to the
de Rham pairing up to the fixed trace comparison scalar (see the proof
of Lemma~\ref{natural}). At the generic fiber, the restriction of this
de Rham pairing along the intersection cohomology injection is precisely
the pairing defining $\chi_{IH}$, by Lemma~\ref{natural}.
\end{proof}

\begin{lemma}\label{generic-IC-realization}
In the situation of Lemma \ref{spread-rational-smoothness},
$$
 \operatorname{DR}_{\eta}
 \bigl([Rf_*IC_{\mathcal Y,\mathbb R}]\bigr)
 =\pi_K\bigl(\chi_{IH}(Y)\bigr)
 \qquad\text{in }W(K).
$$
\end{lemma}
\begin{proof}
Complexify the real intersection complex and apply Riemann--Hilbert. Pro\-per
base change and Lemma~\ref{spread-rational-smoothness}(i) give
$(R^nf_*\mathbb C_{\mathcal Y})[b]$ as the degree-zero perverse cohomology
of its direct image. On removing $[b]$ the induced pairing is the
fiberwise cup-product and trace pairing. By
Lemma~\ref{spread-rational-smoothness}(ii), the generic pairing agrees
with the middle duality pairing of $Y$ up to a nonzero complex scalar.
Such a scalar is a square in $K$, so it does not change the symmetric
Witt class. In odd dimension the alternating pairing contributes zero,
as in the definition of $\operatorname{DR}_\eta$. This gives the stated
Witt class.
\end{proof}

\begin{thm}\label{main-over-complex-function-field}
Let $S$ be a smooth integral complex algebraic variety and let
$K=\mathbb C(S)$.  If $Y$ is a proper geometrically rationally smooth variety
over $K$, then
$$
 \chi_{IH}(Y)=\chi_{mot}(Y)\qquad\text{in }\widehat W(K).
$$
\end{thm}
\begin{proof}
It is enough to treat one equidimensional connected component at a time.
Choose $f:\mathcal Y\to S$ as in Lemma~\ref{spread-rational-smoothness}.
Since $\mathcal Y(\mathbb C)$ is a rational homology manifold, the real
refinement of the Brasselet--Sch\"urmann--Yokura conjecture
\cite[Theorem~1]{FPSaito} gives
$$
 sd_{\mathcal Y}([\operatorname{id}_{\mathcal Y}])
 =[IC_{\mathcal Y,\mathbb R}]
 \qquad\text{in }\Omega_{\mathbb R}(\mathcal Y).
$$
Proper functoriality of $sd$ and of self-dual cobordism gives
$$
 sd_S([\mathcal Y\to S])
 =[Rf_*IC_{\mathcal Y,\mathbb R}]
 \qquad\text{in }\Omega_{\mathbb R}(S).
$$
Applying $\operatorname{DR}_{\eta}$ and using Proposition
\ref{generic-dR-realization} and Lemma \ref{generic-IC-realization}, we obtain
$$
 \pi_K(\chi_{mot}(Y))=\pi_K(\chi_{IH}(Y))
 \qquad\text{in }W(K).
$$

The rank of $\chi_{mot}(Y)$ is the compactly supported Euler
characteristic of $Y$, which agrees with the usual Euler characteristic
because $Y$ is proper. By relative de Rham--Betti comparison, it equals
\[
 \sum_i(-1)^i\dim_K H^i_{dR}(Y/K).
\]
Rational smoothness identifies $H^i_{dR}(Y/K)$ with $IH^i(Y/K)$ by
Definition~\ref{geometric-rational-smoothness} and
Remark~\ref{rem:rational-smoothness-base-change}. Thus $\chi_{IH}(Y)$
has the same rank. Lemma~\ref{rank-witt-injective} lifts the equality
from $W(K)$ to $\widehat W(K)$.
\end{proof}

\begin{notn} Set $K=\overline{\mathbb Q}$. Let $k/K$ be a finitely generated field.  Choose a smooth integral $K$-variety $B$ with function field $k$.  Since $K$ is algebraically closed and $B$ is integral, $B$ is geometrically integral.  Hence
$$B_{\mathbb C}:=B\times_K \mathbb C$$
is integral.  We put
$$k_{\mathbb C}:=\mathbb C(B_{\mathbb C}).$$
Equivalently, $k_{\mathbb C}$ is the compositum of $k$ and $\mathbb C$ over $K$, in a common algebraic closure of the fraction field of $k\otimes_K\mathbb C$.
\end{notn}
\begin{prop}\label{GW-inj} The natural homomorphism
$$\widehat W(k)\longrightarrow \widehat W(k_{\mathbb C})$$
is injective.
\end{prop}
\begin{proof}
Let $y\in\widehat W(k)$ have trivial image and write $y=[q]-[q']$.
The forms $q_{k_{\mathbb C}}$ and $q'_{k_{\mathbb C}}$ have the same class in
$\widehat W(k_{\mathbb C})$, so Witt's cancellation theorem implies that
they are isometric. Let $N$ be their common rank, and choose Gram matrices
$A_0,A_1\in\operatorname{GL}_N(k)$ and an isometry matrix
$$
 P\in\operatorname{GL}_N(k_{\mathbb C}),\qquad
 P^tA_0P=A_1.
$$

Regard the entries of $P$ as rational functions on $B_{\mathbb C}$.  After
replacing $B$ by a non-empty affine open $V$, there are a finitely generated
$K$-subalgebra $R\subset\mathbb C$, an element
$h\in\mathcal O(V)\otimes_KR$, and a matrix
$$
 P_R\in\operatorname{GL}_N
 \bigl((\mathcal O(V)\otimes_KR)[h^{-1}]\bigr)
$$
whose scalar extension to $\mathbb C$ is $P$ and which satisfies
$P_R^tA_0P_R=A_1$.  We include in $h$ all denominators which occur in
$P_R$ and in its inverse.  The set of points $s\in\operatorname{Spec}R$ for
which $h_s$ is not the zero rational function on $V$ is a non-empty open
subset.  Since $K=\overline{\mathbb Q}$ is algebraically closed, it contains
a $K$-point.  Specialization at such a point gives
$$
 P_s\in\operatorname{GL}_N(K(V))=\operatorname{GL}_N(k),
 \qquad P_s^tA_0P_s=A_1.
$$
Thus $q$ and $q'$ are already isometric over $k$, so $y=0$.
\end{proof}

\begin{prop}\label{thm:fgQbar} Let $k$ be finitely generated over $\overline{\mathbb Q}$. Assume that Theorem~\ref{main-a} holds for finitely generated extensions of $\mathbb C$.  Then Theorem~\ref{main-a} holds over $k$.
\end{prop}
\begin{proof} Let $X$ be a proper rationally smooth variety over $k$.  Form $k_{\mathbb C}$ as above and put
$$X_{\mathbb C}:=X\times_k k_{\mathbb C}.$$
Properness and rational smoothness are preserved by extension of scalars, so $X_{\mathbb C}$ is a proper rationally smooth variety over $k_{\mathbb C}$.  Since $k_{\mathbb C}$ is finitely generated over $\mathbb C$, the hypothesis gives
\begin{equation}\label{eq:main-after-C}
  \chi_{IH}(X_{\mathbb C})=
  \chi_{mot}(X_{\mathbb C})
  \quad\text{in }\widehat W(k_{\mathbb C}).
\end{equation}
Let
$$
  \rho:\widehat W(k)\longrightarrow \widehat W(k_{\mathbb C})
$$
be the base-change homomorphism.  By the naturality of the two invariants occurring in Theorem~\ref{main-a} under base change,
$$
  \rho\bigl(\chi_{IH}(X)\bigr)=\chi_{IH}(X_{\mathbb C}),
  \qquad
  \rho\bigl(\chi_{mot}(X)\bigr)=\chi_{mot}(X_{\mathbb C}).
$$
Thus \eqref{eq:main-after-C} says that
$$
  \rho\bigl(\chi_{IH}(X)-\chi_{mot}(X)\bigr)=0.
$$
By Proposition~\ref{GW-inj}, the map $\rho$ is injective.  Hence
$$
  \chi_{IH}(X)=\chi_{mot}(X)
  \quad\text{in }\widehat W(k),
$$
as required.
\end{proof}

\begin{lemma}\label{lem:limit} Assume that Theorem~\ref{main-a} holds over every field finitely generated over $\overline{\mathbb Q}$.  Then it holds over every field $F$ containing $\overline{\mathbb Q}$.
\end{lemma}
\begin{proof}
Let $F$ contain $\overline{\mathbb Q}$ and let $X$ be a proper rationally
smooth variety over $F$. By additivity on connected components, we may
assume that $X$ is of pure dimension. The field $F$ is the filtered
union of its subfields finitely generated over $\overline{\mathbb Q}$.
By finite presentation, $X$ has a model $X_0$ over one such subfield
$k_0$. Properness and pure dimension descend along $F/k_0$.
By Remark~\ref{rem:rational-smoothness-base-change}, the canonical
morphism defining rational smoothness for $X_0$ is a quasi-isomorphism
because it becomes one over $F$.

The hypothesis gives $\chi_{IH}(X_0)=\chi_{mot}(X_0)$ in
$\widehat W(k_0)$. The map $\widehat W(k_0)\to\widehat W(F)$ sends
$\chi_{mot}(X_0)$ to $\chi_{mot}(X)$ by naturality. It also sends
$\chi_{IH}(X_0)$ to $\chi_{IH}(X)$, since intersection cohomology and
its duality pairing commute with extension of scalars, as in the
proof of Lemma~\ref{natural}. This gives the required equality over $F$.
\end{proof}

\begin{proof}[Proof of Theorem~\ref{main-a}]
Every finitely generated extension of $\mathbb C$ is the function field
of a smooth integral complex variety, obtained by taking the smooth
locus of an integral model. Rational smoothness is preserved by field
extension by Remark~\ref{rem:rational-smoothness-base-change}, so
Theorem~\ref{main-over-complex-function-field} applies over every such
field. Proposition~\ref{thm:fgQbar} then gives the assertion over every
finitely generated extension of
$\overline{\mathbb Q}$. Lemma~\ref{lem:limit} extends it to every field
containing $\overline{\mathbb Q}$.
\end{proof}

\end{document}